\documentclass[11pt,a4paper]{amsart}
\IfFileExists{lmodern.sty}{%
  \usepackage[T1]{fontenc}%
  \usepackage{lmodern}%
}{}
\IfFileExists{geometry.sty}{%
  \usepackage[inner=26mm,outer=26mm,top=26mm,bottom=27mm]{geometry}%
}{%
  \setlength{\textwidth}{158mm}%
  \setlength{\textheight}{244mm}%
  \setlength{\oddsidemargin}{\dimexpr 26mm-1in\relax}%
  \setlength{\evensidemargin}{\dimexpr 26mm-1in\relax}%
  \setlength{\topmargin}{\dimexpr 26mm-1in-\headheight-\headsep\relax}%
}
\usepackage{amssymb}
\usepackage{comment}
\usepackage{mathtools}
\IfFileExists{xcolor.sty}{\usepackage{xcolor}}{\usepackage{color}}
\definecolor{linkink}{rgb}{0.098,0.255,0.4}
\usepackage[colorlinks=true,bookmarksnumbered=true]{hyperref}
\hypersetup{
  allcolors=linkink,
  pdfauthor={Xianyu Hu and Maximilian Schimpf},
  pdftitle={Minimal categorical resolutions need not exist}
}
\allowdisplaybreaks[1]
\theoremstyle{definition}
\newtheorem{theorem}{Theorem}[section]
\newtheorem{theorema}{Theorem}

\newtheorem{theoremb}[theorema]{Theorem}

\newtheorem{conjecture}{Conjecture}
\newtheorem{lemma}[theorem]{Lemma}
\newtheorem{proposition}[theorem]{Proposition}
\newtheorem{remark}[theorem]{Remark}
\numberwithin{equation}{section}
\newcommand{\cA}{\mathcal A}
\newcommand{\cB}{\mathcal B}
\newcommand{\cC}{\mathcal C}
\newcommand{\cD}{\mathcal D}
\newcommand{\cH}{\mathcal H}
\newcommand{\cK}{\mathcal K}
\newcommand{\cL}{\mathcal L}
\newcommand{\cM}{\mathcal M}
\newcommand{\cN}{\mathcal N}
\newcommand{\cO}{\mathcal O}

\newcommand{\cT}{\mathcal T}
\newcommand{\cV}{\mathcal V}
\newcommand{\bA}{\mathbb A}
\newcommand{\bC}{\mathbb C}
\newcommand{\bP}{\mathbb P}
\newcommand{\bZ}{\mathbb Z}
\newcommand{\bS}{\mathbb S}
\newcommand{\bL}{\mathbf L}
\newcommand{\bR}{\mathbf R}
\newcommand{\Db}{D^{b}_{\text{coh}}}
\newcommand{\RsHom}{\mathbf R\mathcal H\!om}
\newcommand{\sHom}{\mathcal H\!om}
\newcommand{\sEnd}{\mathcal E\!nd}
\DeclareMathOperator{\Perf}{Perf}

\DeclareMathOperator{\Hom}{Hom}
\DeclareMathOperator{\Ext}{Ext}
\DeclareMathOperator{\End}{End}

\DeclareMathOperator{\Per}{Per}
\DeclareMathOperator{\Spec}{Spec}

\DeclareMathOperator{\id}{id}

\begin{document}
\nocite{AP,Des,BKS,BO,KO,Bl,KPS,Kuz,KuzICM,Real,Gen,Tilt,SVdB,Stacks,VdB,Ord,KS,LS,BB,Bon13}
\title{Minimal categorical resolutions need not exist}
\author{Xianyu Hu}
\address[Xianyu Hu]{Fakult\"at f\"ur Mathematik,
  Technische Universit\"at M\"unchen, M\"unchen, Germany}
\email{\href{mailto:xianyu.hu@tum.de}{xianyu.hu@tum.de}}

\author{Maximilian Schimpf}
\address[Maximilian Schimpf]{Shanghai Center for Mathematical Sciences, Fudan University, Shanghai, China}
\email{\href{mailto:maxschimpf@fudan.edu.cn}{maxschimpf@fudan.edu.cn}}
\date{}
\begin{abstract}
We construct a normal projective Gorenstein fourfold with rational singularities
that, despite having a geometric crepant resolution and an NCCR,
admits no minimal categorical resolution in the sense of Kuznetsov
and has two non-equivalent indecomposable strongly crepant resolutions.
Moreover, we show that $\Spec(\bC)$ has no minimal categorical resolution
in the sense of Bondal--Orlov.
\end{abstract}
\maketitle

\section*{Introduction}

Resolution of singularities is a central notion in algebraic geometry. 
Though any variety is easily shown to have a normalization,
the existence of a resolution of singularities is a deep theorem \cite{Hir,ResLean}
and there is typically no universal resolution
through which all others factor.
However, it is known that any two crepant resolutions of a given
complex projective threefold with terminal singularities
have equivalent derived categories \cite{BO,BO95,Bri},
which led to the hope that every variety may have
a unique minimal resolution in some non-commutative sense \cite[\S5]{BO}
and that the minimal model program may perhaps be most naturally expressed
in terms of non-commutative algebraic geometry \cite[p.~4]{BO95}, \cite[\S\S4--5]{BO}. 

Following \cite{Kuz}, a \textit{categorical resolution} of a complex variety $Y$
is a $\bC$-linear triangulated category $\cD$,
arising as an admissible subcategory of $\Db(Z)$ for some smooth complex $Z$,
together with exact $\bC$-linear functors
\[
    \pi^*\colon\Perf(Y)\longrightarrow\cD \text{   and   } \pi_*\colon\cD\longrightarrow\Db(Y)
\]
and natural equivalences $\Hom(\pi^*P,T)\cong\Hom(P,\pi_*T)$ for $P\in\Perf(Y)$ and
$T\in\cD$ so that the unit $P\to\pi_*\pi^*P$ is an isomorphism.
For example, if $Y$ has rational singularities
and $\rho\colon W\to Y$ is a resolution, every
admissible subcategory $\cD\subset\Perf(W)$ containing
$\bL\rho^*\Perf(Y)$ is a categorical resolution of $Y$ and we will assume
all categorical resolutions to be of this shape. 

We call $\cD$
\textit{minimal} if it is a \textit{subresolution} of every other categorical
resolution of $Y$ meaning that $\cD$ embeds as an admissible full subcategory
compatibly with $\pi_*$. 

An important problem of this definition is that these embeddings are
not required to be unique.
Indeed, since crepant resolutions often admit many derived auto-equivalences
fixing the base $Y$ \cite[Corollaries~5.23--5.24]{DW},
this would be too much to hope for.
Since minimal categorical resolutions are thus not characterized
by a universal property, it is furthermore not obvious
whether they are unique or not. Nonetheless:

\begin{conjecture}[
{\cite[\S4]{Kuz}, \cite[Conjecture 4.2]{KuzICM}}]\label{conj:BO}
Any complex quasi-projective $Y$ admits a unique minimal categorical resolution.
\end{conjecture}

It was also expected that crepant resolutions always give rise to
minimal categorical resolutions.
More generally, we call a subresolution $\cD\subset \Perf(W)$
of some geometric resolution $\rho\colon W\rightarrow Y$ \textit{strongly crepant}
if it is $Y$-linear i.e. stable under tensoring with
$\bL\rho^*\Perf(Y)$ and if the identity is a relative Serre functor,
meaning that there are natural isomorphisms 
\begin{equation}\label{eq:sc}
 \RsHom_{\cO_Y}\bigl(\sHom_Y(F,G),\cO_Y\bigr)\cong\sHom_Y(G,F),
\end{equation}
where we put $\sHom_Y(F,G)\coloneqq \bR\rho_*\RsHom_{\cO_W}(F,G)$. 
It is known that the derived category of a crepant resolution gives rise
to a strongly crepant resolution\footnote{For geometric
crepant resolutions see \cite[\S3, before Definition~3.5]{Kuz}.
For the NCCR conjecture in the affine Gorenstein case
see \cite[Conjecture~2.16]{VdBoverview}.},
which is also conjectured of derived categories of NCCRs\footnote{i.e.
noncommutative crepant resolutions in the sense of Van den Bergh \cite{Ord}.}.
Thus Kuznetsov conjectured:

\begin{conjecture}[{\cite[Conjecture 4.10]{Kuz}}]\label{conj:Kuz}
Every strongly crepant categorical resolution of $Y$ is minimal and all
strongly crepant categorical resolutions of $Y$ are equivalent.
\end{conjecture}

This is a strenghtening of conjectures \cite[Conjecture~10]{BO} and
\cite[Conjecture 4.6]{Ord} stating that all (noncommutative) crepant resolutions
are derived equivalent.

We now give a counterexample to Conjectures \ref{conj:BO} and \ref{conj:Kuz}.
For generic elements $s,t,u\in H^0(\bP^5,\cO(4))$ and $v_1,v_2\in H^0(\bP^5,\cO(2))$,
we consider the fourfold
$$Y = V(st-u(u+v))\subset \bP^5,$$
where $v=v_1v_2$, as well as the natural projection
$$p\colon X = V(s\lambda+u\mu,(u+v)\lambda+t\mu)\subset \bP^1_{[\lambda:\mu]}\times\bP^5\rightarrow Y.$$
We claim:

\begin{theorema}\label{thm:A}
$Y$ is normal and Gorenstein with rational
singularities and $p\colon X\rightarrow Y$ is a small crepant resolution.
Moreover, there is another strongly crepant resolution $\cD$ of $Y$ so that:

\begin{enumerate}
\item\label{item: common denominator}
There is a blowup $W\rightarrow X$ at a smooth center
so that $\cD$ is a subresolution of $W\rightarrow X\rightarrow Y$.
Moreover, there is a Zariski open cover $Y=U_1\cup U_2$
and $U_i$-linear equivalences\footnote{Here and throughout the paper,
we use restrictions of admissible subcategories
in the sense of  \cite[\S5.1]{KuzBaseChange}.}
$\cD|_{U_i}\simeq \Db(p^{-1}(U_i))$ for $i=1,2$
compatible with pushforward and pullback.
\item\label{item: nccr} $p\colon X\rightarrow Y$ is an NCCR.
More precisely, there is a reflexive coherent sheaf $\cM$
on $Y$ so that $\cA=\sEnd_{\cO_Y}(\cM)$ is maximal Cohen-Macaulay
of finite global dimension and there is an equivalence
$\Db(X)\simeq \Db(Y,\cA)$ compatible with natural pullbacks
and pushforwards, where $\Db(Y,\cA)\subset D^b(\text{LMod}_{\cA})$
is the full subcategory spanned by complexes with coherent cohomology.
\item\label{item: the final whopper}
$\Db(X)$ and $\cD$ are not equivalent as $\mathbb{C}$-linear triangulated categories
and none of the two contains any nontrivial $\mathbb{C}$-linear
admissible subcategories.
In particular, $\Db(X)$ and $\cD$ admit no common categorical subresolution.
\end{enumerate}
\end{theorema}
\begin{remark}\label{rem:KPS}
\begin{enumerate}
    \item Recall from \cite[Propositions~3.17 and~3.24]{Gen} that any fully faithful
    $\mathbb{C}$-linear triangulated functor
    from a smooth idempotent complete dg category
    to a proper triangulated category is admissible.
    Thus Theorem \ref{thm:A}\eqref{item: the final whopper}
    even rules out a common resolution embedding fully faithfully
    into both $\Db(X)$ and $\cD$.
    \item Theorem \ref{thm:A} contradicts \cite[Proposition~5.8]{KPS},
    which asserts that any two indecomposable strongly crepant resolutions
    which are subresolutions of a common geometric resolution
    must already be equivalent.
    Indeed, their proof assumes that the intersection
    of two admissible subcategories is admissible,
    which fails in general \cite[Lemma~4]{Bon13}.
\end{enumerate}
\end{remark}

As is visible from Theorem \ref{thm:A}\eqref{item: common denominator},
$\cD$ is obtained by gluing $\Db(p^{-1}(U_1))$ and $\Db(p^{-1}(U_2))$
along a non-trivial autoequivalence of $\Db(p^{-1}(U_1\cap U_2))$,
which exploits the problematic non-uniqueness that we pointed out above.
Indeed, despite the fact that the definition of $Y$ may at first seem random,
we hope to convince the reader in Section \ref{subsec:local}
that our construction is a very natural way to realize this strategy.

Moreover, this seems to suggest that if there is a wellbehaved theory of
non-commutative geometry realizing the dreams
of Bondal and Orlov~\cite{BO}, then it should not allow
these kinds of glueings and cannot contain $\cD$ as an object.

Let us also point out that there are numerous variations of Conjectures \ref{conj:BO} and
\ref{conj:Kuz} in the literature, such as
\cite[Conjecture~4.10]{Kuz}, \cite[Conjecture~4.2]{KuzICM}
and \cite[Conjecture~4.1.1]{Abuaf}.
Among the general formulations of these conjectures known to us,
the only one that survives the counterexample of
Theorem~\ref{thm:A} is the original formulation of
Conjecture~\ref{conj:BO} by Bondal and Orlov~\cite[\S5]{BO},
in which the resolving category is required to be
the bounded derived category of an abelian category
of finite homological dimension.
We record here a simple counterexample to that version for $Y=\Spec(\bC)$
as no counterexample seems to have been spelled out in the literature as far as we know:\\
Let $\text{SL}_2$ act on $\bA^2$ in the standard way and consider the abelian category
\[
    \cC\coloneqq\text{Coh}_0([\bA^2/\text{SL}_2]) = \bigl\{ F\in \text{Coh}([\bA^2/\text{SL}_2])\bigm| F|_{\bA^2\setminus\{0\}}=0\bigr\}
\]
and the thick triangulated subcategory
\[
    \cK = \bigl\{ E \in D^b(\cC) \bigm| \bR q_*E = 0 \bigr\},
\]
where $q\colon [\bA^2/\text{SL}_2]\rightarrow \Spec(\bC)$ is the canonical morphism. Then:
\begin{theoremb}\label{thm:B}
    The pair $(\cC,\cK)$ is a categorical desingularization of
    $\Db(\Spec(\bC))$ in the sense of Bondal and Orlov~\cite{BO}.
    Moreover, there is no categorical desingularization
    that fully faithfully embeds in both $D^b(\cC)$ and $\Db(\Spec(\bC))$.
\end{theoremb}

\subsection*{Organization of the paper}
In Section~\ref{sec:construction} we prove Theorem~\ref{thm:A}.
In Lemma~\ref{lem:Y} and Proposition~\ref{prop:nccr}, we study the small resolution $p\colon X\to Y$ and the associated NCCR.
We then construct $\cD$ and prove in Proposition~\ref{prop:crepant}
that it is strongly crepant. Finally, we show that $\Db(X)$ and $\cD$
are not equivalent (Proposition~\ref{prop:inequivalent}) and that neither
admits a nontrivial semiorthogonal decomposition
(Proposition~\ref{prop:indec}).
We then prove Theorem~\ref{thm:B} in Section~\ref{sec:point}.

\subsection*{Acknowledgements}
The second author would like to thank
the Shanghai Center for Mathematical Sciences, Fudan University,
for supporting him as a postdoctoral researcher
during part of the writing of this paper. 

\subsection*{AI disclosure}
This project started when the authors found a non-geometric counterexample
to Conjecture \ref{conj:BO} by prompting ChatGPT 6.2 Astra.
Theorem \ref{thm:B} and its proof arose in conversation with the same model.
No AI tools were used for Theorem \ref{thm:A}, its proof
and finding the relevant counterexample.
Beyond that, the authors used ChatGPT 6.2 Astra and ChatGPT 6.3 Astra
for proofreading and finding references and mistakes.

\subsection*{Conventions}
All schemes are over $\bC$ and all functors are exact and $\bC$-linear
unless otherwise stated. 

For any resolution $\rho\colon W\rightarrow Y$ with $Y$ Gorenstein, put
$\omega_\rho\coloneqq\omega_W\otimes\rho^*\omega_Y^{-1}$.
For any $Y$-linear admissible subcategory
$\iota\colon \cD\hookrightarrow \Db(W)$ containing $\bL\rho^*\Perf(Y)$
we write $\iota^!$ and $\iota^*$ for the right and left adjoints
of $\iota$ respectively and 
\begin{equation}\label{equation: serre formula}
    \bS_{\cD/Y}=\iota^!(\iota(-)\otimes^{\bL}\omega_\rho)
\end{equation} 
for the relative Serre functor, which satisfies 
\[
    \RsHom_{\cO_Y}(\sHom_Y(F,G),\cO_Y)\cong \sHom_Y(G,\bS_{\cD/Y}F),
\]
where $\sHom_Y(F,G)\coloneqq \bR \rho_*\RsHom_{\cO_W}(F,G)$.
Note moreover that $\bS_{\cD/Y}$ is invertible with inverse
$\bS_{\cD/Y}^{-1}=\iota^*(\iota(-)\otimes^{\bL}\omega_\rho^{-1})$.

\section{The two resolutions}\label{sec:construction}
\subsection{Basic properties of $p\colon X\rightarrow Y$}

In this section we prove that $p\colon X\rightarrow Y$ is a small crepant resolution
and can be realized as an NCCR. Indeed, recall
that $s,t,u$ are general sections of $\cO_{\bP^5}(4)$ and $v_1,v_2$ general sections of
$\cO_{\bP^5}(2)$. Put $v=v_1v_2$ and set
\[
 Y=V(st-u(u+v)),\qquad \cH=\cO_Y(2),\qquad C_i=V(s,t,u,v_i) \text{ for } i=1,2.
\]
We equip $C=C_1\cup C_2$ with its reduced scheme structure and put $Z=C_1\cap C_2$.
Let $$X = V(s\lambda+u\mu,(u+v)\lambda+t\mu)\subset \bP^1_{[\lambda:\mu]}\times\bP^5.$$
Note that the projection onto $\bP^5$ factors through $Y$
as the equation cutting out $Y$ is the determinant
of the two equations cutting out $X$. We write $\cL$ for the
pullback of $\cO_{\bP^1}(1)$ and $\ell_c=p^{-1}\{c\}$ for $c\in C$. Then we have:

\begin{lemma}\label{lem:Y}
\begin{enumerate}
\item\label{Y1}
The curves $C_1,C_2$ are smooth and irreducible and $\#Z=256$.
Moreover, we have $\operatorname{Sing}(Y)_{\mathrm{red}}=C$
and $Y$ is irreducible, normal and Gorenstein with $\omega_Y\cong \cH$.

\item\label{Y2} For each closed point $c\in C$ and any local trivialization
$\cO_{\bP^5}(1)\cong \cO_{\bP^5}$ we have \'etale coordinates $(s,t,u,a,b)$
near $c\in\bP^5$, which are centered at $c$ and so that
$(a,b)=(v_1,v_2)$ if $c\in Z$ and $a=v$ if $c\not\in Z$.
\item\label{Y3}
The fourfold $X$ is smooth and $p$ is a small crepant resolution.
Furthermore, $p$ is an isomorphism over $Y\setminus C$ and $p^{-1}(C)=\bP^1\times C$.
In particular, we have
$\omega_X\cong p^*\cH$ and $p^!\cO_Y\cong\cO_X$.

\item\label{Y4}
We have $p_*\cO_X=\cO_Y$ and $R^ip_*\cL^{\otimes k}=0$ for all $i>0$ and
$k\geq-1$. In particular, $Y$ has rational singularities.
\end{enumerate}
\end{lemma}

\begin{proof}
It follows from Bertini that $C_1$ and $C_2$ are smooth and connected
and the vanishing loci of $s,t,u,v_1$ and $v_2$ intersect transversally.
Thus, B\'ezout implies that $\#Z=\#V(s,t,u,v_1,v_2)=4^3\cdot 2^2=256$.
This transversality also implies \eqref{Y2} if $c\in Z$
and the case $c\not\in Z$ follows since one of $v_1$ or $v_2$ becomes a unit then.
From this, we also get coordinates for $X$ over $c$:
If $\mu\neq 0$, then we have $u=-s\lambda/\mu$ and $t=(s\lambda/\mu-v)\lambda/\mu$
near $p^{-1}(c)\subset X$,
hence $p^{\#}(s),p^{\#}(a),p^{\#}(b),\lambda/\mu$ are \'etale coordinates
and thus $X$ is smooth there.
Similarly, for $\lambda\neq 0$ one can see that
$p^{\#}(t),p^{\#}(a),p^{\#}(b),\mu/\lambda$ give \'etale coordinates.
Thus, $X$ is smooth in a neighborhood of $p^{-1}(C)$.
It moreover follows straight from the definitions that $p$
is an isomorphism over $Y\setminus C$ and $p^{-1}(C)=\bP^1\times C$.
To show that $X$ is smooth it thus suffices to show that $Y\setminus C$ is smooth.
By generic smoothness it suffices to prove that
$Y_{\mathrm{univ}}\setminus C_{\mathrm{univ}}$ is smooth,
where $Y_{\mathrm{univ}}\subset \bP^5\times B$ is the total space
of the family of such hypersurfaces,
$B=H^0(\bP^5,\cO_{\bP^5}(4))^{\oplus 3}\oplus H^0(\bP^5,\cO_{\bP^5}(2))^{\oplus 2}$
and $C_{\mathrm{univ}}\subset Y_{\mathrm{univ}}$ is the family of $C$'s as above.
Indeed, for any singular point $(x,(s,t,u,v_1,v_2))\in Y_{\mathrm{univ}}$
choose $i$ so that $X_i(x)\ne 0$.
We may then use the Jacobian criterion and take the derivatives of the defining equation
with respect to the coefficients of $X_i^4$ in $s,t$ and $u$.
This gives $s(x)=t(x)=2u(x)+v_1(x)v_2(x)=0$,
which together with the hypersurface equation implies
$0=u(x)(u(x)+v_1(x)v_2(x))=-u(x)^2$ and thus also $v_1(x)v_2(x)=0$.
This altogether gives $x\in C$ as desired.
Indeed, we do not just have
$\operatorname{Sing}(Y)_{\mathrm{red}}\subset C$, but even equality
since the equation cutting out $Y$ vanishes to second order on $C$.
For the rest of \eqref{Y1}, adjunction implies $\omega_Y\cong\cH$,
$Y$ is Gorenstein since it is a hypersurface \cite[0BVA]{Stacks}
and since $Y$ is Cohen-Macaulay and smooth in codimension $\leq 2$
it is also normal by Serre's criterion \cite[0345]{Stacks}.
Finally, $Y$ is connected by \cite[Corollary III.7.9]{Hartshorne}
and thus irreducible by normality. This finishes the proof of \eqref{Y1}.

To show that $p$ is crepant, one may either use the fact that
$p^*\omega_Y$ and $\omega_X$ are isomorphic on the complement of a codimension $2$ subset
or the adjunction formula for the embedding $X\subset \bP^1\times \bP^5$
to conclude $\omega_X\cong p^*\omega_Y\cong p^*\cH$.
Since both $X$ and $Y$ are Gorenstein, duality now gives
$p^!\cO_Y = \omega_X\otimes p^*\omega_Y^{\vee} = \cO_X$,
finishing the proof of \eqref{Y3}.

For \eqref{Y4}, we note that $p_*\cO_X=\cO_Y$ follows from \cite[0AY8]{Stacks}.
Moreover, letting $\iota\colon X\hookrightarrow \bP^1_Y$ be the closed embedding,
we have a surjection $\cO_{\bP^1_Y}(k)\twoheadrightarrow \iota_*(\cL^{\otimes k})$
and due to the fact that $\mathrm{pr}\colon \bP^1_Y\rightarrow Y$
has cohomological dimension $1$, we get $R^{i}p_*(\cL^{\otimes k})=0$ for $i\geq 2$
and a surjection
$R^1\mathrm{pr}_*\cO_{\bP^1_Y}(k)\twoheadrightarrow R^1p_*(\cL^{\otimes k})$.
This implies the desired vanishing for $k\geq -1$
and the case $k=0$ gives the claim about rational singularities.
\end{proof}

We will now show that the categorical resolution associated to
$p\colon X\rightarrow Y$ is also equivalent to the categorical resolution
arising from an NCCR.
More precisely, let $\cV=\cO_X\oplus\cL$, $\cA=p_*\sEnd_{\cO_X}(\cV)$
and $\cM=p_*\cV$. We then obtain a functor 
\[
 \Phi=\bR p_*\RsHom_{\cO_X}(\cV^\vee,-)\colon
 \Db(X)\longrightarrow \Db(Y,\cA).
\]
Indeed, for any object $E\in \Db(X)$ one can realize
$\RsHom_{\cO_X}(\cV^\vee,E)$ as an element of $D(\text{LMod}_{\sEnd_{\cO_X}(\cV)})$
by observing that $\sHom_{\cO_X}(\cV^\vee,-)$ naturally factors over
$\text{LMod}_{\sEnd_{\cO_X}(\cV)}\rightarrow \text{Mod}_{\cO_X}$.
Therefore $\Phi(E)$ can be realized as a complex of
$\bR p_*\sEnd_{\cO_X}(\cV)=p_*\sEnd_{\cO_X}(\cV)$-modules,
where the last equality follows from Lemma \ref{lem:Y}\eqref{Y4}.
We are now ready to prove Theorem \ref{thm:A}\eqref{item: nccr}:
\begin{proposition}\label{prop:nccr}
The sheaf $\cM$ is maximal Cohen--Macaulay and reflexive,
and $\cA=\sEnd_{\cO_Y}(\cM)$ is an NCCR.
Moreover, $\Phi$ is a $Y$-linear equivalence and we have natural isomorphisms
$\Phi\circ \bL p^*(-) \cong \cM\otimes_{\cO_{Y}}^{\bL}(-)$
as well as $\RsHom_{\cA}(\cM,\Phi(-))\cong \bR p_*(-)$. 
\end{proposition}
\begin{proof}
The compatibility with pullback and $Y$-linearity follow
from the projection formula \cite[08EU]{Stacks} and $\bR p_*\cV = p_*\cV=\cM$,
which holds by Lemma \ref{lem:Y}\eqref{Y4}.
For compatibility with pushforward, let $e\in H^0(Y,\cA)$
be the projector onto the summand $\cO_X$ of $\cV$.
Then $\cM\cong\cA e$ and hence
$\RsHom_{\cA}(\cM,\Phi(-))\cong e\Phi(-)\cong\bR p_*(-)$. 

To show that $\Phi$ is an equivalence, note that over each affine open of $Y$,
the line bundle $\cL$ is ample and globally generated, $p$ has
fibers of dimension at most one, and $\bR p_*\cO_X=\cO_Y$. It now follows from the proof of
\cite[Proposition 3.2.5]{VdB} and the fact that $R^1p_*\cL^{\vee}=0$
by Lemma \ref{lem:Y}\eqref{Y4} that $\cV^\vee=\cO_X\oplus\cL^\vee$
is a local projective generator for $^0\Per(X/Y)$
in the sense of \cite[\S3.3]{VdB}.
Since $p_*\sEnd_{\cO_X}(\cV^\vee)\cong\cA^{\mathrm{op}}$, \cite[Proposition
3.3.1]{VdB} implies that $\Phi$ is an equivalence.
Moreover, the same argument gives an equivalence
$\Db(p^{-1}(Y^\circ))\simeq\Db(Y^\circ,\cA|_{Y^\circ})$
for any affine open $Y^\circ\subset Y$.
Hence it follows from \cite[Theorem~1.5(2)]{IW} that $\cA(Y^\circ)$
is an NCCR and therefore reflexive.
It also follows from \cite[0EBJ]{Stacks} that
$\cM=i_*(\cV|_{X\setminus p^{-1}(C)})$ is reflexive,
where $i\colon X\setminus p^{-1}(C)=Y\setminus C\hookrightarrow Y$ is the inclusion.
In particular, the canonical morphism
$\cA\rightarrow \sEnd_{\cO_Y}(\cM)$ is by \cite[0AY4]{Stacks}
a morphism of reflexive sheaves that is an isomorphism in codimension
$\leq 1$ and hence an isomorphism by \cite[0EBJ]{Stacks}.
Finally, since $\cO_Y$ is a direct summand of $\cM$,
it follows that $\cM$ must also be a direct summand of $\cA$
and hence is maximal Cohen-Macaulay as desired.
\end{proof}

\subsection{Construction of $\cD$ and strong crepancy}\label{subsec:local}
We now give an exposition of the intuition behind our construction of $\cD$,
after which we will present a rigorous version:

As we mentioned in the introduction, we want to construct our second
strongly crepant resolution $\cD$ by finding
an appropriate Zariski cover $Y=U_1\cup U_2$ and
a non-trivial auto-equivalence $\Theta$ of $\Db(p^{-1}(U_1\cap U_2))$
along which we can glue $\Db(p^{-1}(U_1))$ and $\Db(p^{-1}(U_2))$
back together in a nasty way.
It is important for $\Theta$ to not be compatible with
any auto-equivalence of $\Db(p^{-1}(U_1))$ or $\Db(p^{-1}(U_2))$
as we will otherwise get $\cD\simeq \Db(X)$. 

Indeed, one can deduce from Lemma \ref{lem:Y}\eqref{Y2} that \'etale
locally around any $c\in C\setminus Z$ we have $Y\cong Y_0\times \bA^1$,
where $Y_0=V(xy-zw)\subset \bP^4_{a,x,y,z,w}$ is the base of the Atiyah flop
and $C=\{[1:0:0:0:0]\}\times \bA^1$.
Over this neighborhood, we also have $X\cong X_+\times \bA^1$,
where $X_+\rightarrow Y_0$ is one of the two crepant resolutions of $Y_0$.
Since there is a well-known non-trivial auto-equivalence on $X_+$
that fixes $Y_0$, given by a spherical twist,
we get a reasonable candidate for
$\Theta\in \operatorname{Aut}(\Db(p^{-1}(Y\setminus Z)))$
by performing this twist over every point of $C_1\setminus Z$.
It now seems unlikely that $\Theta$ could extend beyond $Y\setminus Z$
as the spherical twist over $C_1\setminus Z$ and the identity over $C_2\setminus Z$
seem to "clash" over any point of $Z$.
We can then choose $Y\setminus Z\subsetneq U_1,U_2\subset Y$
to be any open sets covering $Y$ so that $U_1\cap U_2=Y\setminus Z$.

To make this rigorous, we will now and for the rest of this paper fix
a partition $Z=Z_1\sqcup Z_2$ into two nonempty sets and write
$U_i=Y\setminus Z_i$ for $i=1,2$ and $U_3=U_1\cap U_2=Y\setminus Z$.

We further write $g\colon W = \operatorname{Bl}_{p^{-1}(C_1)} X\rightarrow X$
for the blow-up at $p^{-1}(C_1)$, $j\colon E\hookrightarrow W$
for the exceptional divisor and
$q_E\colon E\rightarrow p^{-1}(C_1)$ and $r\colon p^{-1}(C_1)\rightarrow C_1$
for the natural projections.
Note that $W$ is smooth as it is a blow-up of $X$ at the smooth center
$p^{-1}(C_1)\cong \bP^1\times C_1$ and by Lemma \ref{lem:Y}\eqref{Y3} we also have
$\omega_\rho\cong\cO_W(E)$, where $\rho = p\circ g$.
For any open $U\subset Y$ we write $X_U=p^{-1}(U)$ and $W_U=\rho^{-1}(U)$.
The blow-up and projective
bundle formulas \cite[Theorems~B and~C]{Bl} now give admissible subcategories
\[
 \cK_E=\bR j_*\bigl(\cO_E(E)\otimes \bL q_E^*\bL r^*\Perf(C_1)\bigr)\text{ and }
 \cT={}^\perp\cK_E\supset\bL g^*\Db(X)
\]
of $\Db(W)$. For $\iota\colon\cT\hookrightarrow\Db(W)$ and
$\bS=\bS_{\cT/Y}$ set
\[
 e_1=\bL g^*,\text{ } e_2=\bS^2e_1\text{ and }
 \cD_i=e_i(\Db(X))\text{ for } i=1,2.
\]
Note that both $e_1$ and $e_2$ are $Y$-linear and admissible. Applying $\iota^!$ to
$0\to\cO_W\to\cO_W(E)\to j_*\cO_E(E)\to0$, we get
$\bS(\cO_W)\cong\cO_W$ since $j_*\cO_E(E)\in\cK_E$. Thus we have
\begin{equation}\label{eq:OW}
 e_1(\cO_X)\cong e_2(\cO_X)\cong\cO_W \text{ and }
 \bL\rho^*\Perf(Y)\subset\cD_1\cap\cD_2.
\end{equation}

Recall moreover that linear admissible components and their projections restrict
to open subsets by base change and that membership can be checked locally
\cite[Theorem~3.12, Proposition~3.13 and Corollary~3.17]{Des}.

The following Lemma is key to the construction of $\cD$
as well as proving that $\cD\not\simeq \Db(X)$ later on.
\begin{lemma}\label{lem:twist}
We have $\cD_1|_{U_3}=\cD_2|_{U_3}$ and the auto-equivalence
$\Theta=(e_1|_{U_3})^{-1}\circ(e_2|_{U_3})$ is the identity on $U_3\setminus C_1$. Moreover, 
$\Theta(S_c)\cong S_c[-2]$ for $S_c=\cO_{\ell_c}(-1)$ at every closed
point $c\in C_1\setminus Z$.
\end{lemma}
\begin{proof}
    It follows from the construction \cite[Theorems~B and~C]{Bl} that
    the projective bundle and blow-up decompositions are stable
    under flat base change to $U_3\subset Y$
    and so are the associated inclusions and their adjoints \cite[Lemma 2.12]{Perry}.
    By \eqref{equation: serre formula} the Serre functor
    is also preserved under flat base change,
    which implies $e_1|_{U_3\setminus C_1}\cong e_2|_{U_3\setminus C_1}$
    as $\bS|_{U_3\setminus C_1}=\bS_{p^{-1}(U_3\setminus C_1)/(U_3\setminus C_1)}=\id_{\Db(p^{-1}(U_3\setminus C_1))}$,
    where we used that $p$ is crepant
    and $\cT|_{U_3\setminus C_1}=\Db(p^{-1}(U_3\setminus C_1))$.
    This also gives $\cD_1|_{U_3\setminus C_1}=\cD_2|_{U_3\setminus C_1}$. 
    For the remaining claims we fix a closed point $c\in C_1\setminus Z$
    and recall from Lemma \ref{lem:Y}\eqref{Y2} that there is a neighborhood
    $c\in U\subset U_3\setminus C_2$ and $b\in \cO_Y(U)$ so that 
    \begin{align*}
        h\colon U&\longrightarrow Y_0\times \bA^1=V(xy-zw)\times \bA^1\subset \bP_{a,x,y,z,w}^4\times \bA^1\\
        x&\longmapsto ([1:s(x):t(x):u(x):u(x)+v(x)],b(x))
    \end{align*}
    is \'etale and we may assume that $h^{-1}\{h(c)\}=\{c\}$. 
    
    Using the conventions of \cite[Example~1.5]{BKS}, we let
    $X_\pm\rightarrow Y_0$ be the two crepant resolutions of $Y_0$ and
    $X_+\xleftarrow{p_+} W_0 \xrightarrow{p_-} X_-$ the natural projections
    with $W_0=X_+\times_{Y_0} X_-$
    and note that $p^{-1}(U)\rightarrow U$ and $\rho^{-1}(U)\rightarrow U$
    are the pullbacks of $X_+\times\bA^1\rightarrow Y_0\times\bA^1$
    and $W_0\times\bA^1\rightarrow Y_0\times\bA^1$ along $h$.
    Writing $i_\pm=\bL p_{\pm}^*$, $\cA_{\pm}=\operatorname{im}(i_\pm)$
    and $P_\pm=i_\pm \bR (p_\pm)_*$, it follows from
    \cite[proof of Proposition~3.15(iii) and Remark~3.16]{KuzSim} that
    $\cA_\pm$ are opposite components of a four-periodic
    semiorthogonal decomposition of $\cT_0\coloneqq{}^\perp\langle\cO_{\bP^1\times\bP^1}(-1,-1)\rangle$.
    It thus follows that $\bS_0\coloneqq\bS_{\cT_0/Y_0}$ exchanges $\cA_+$ and
    $\cA_-$ by Serre rotation. Since $X_\pm\to Y_0$ are crepant,
    we have $P_\pm\bS_0|_{\cA_\pm}\cong\id_{\cA_\pm}$ and hence
    \[
        \bS_0^{-2}|_{\cA_+}\cong P_+P_-|_{\cA_+}.
    \]
    Under the equivalence $i_+$ the right-hand side is precisely
    the flop--flop functor, whose inverse is the spherical twist
    around $S=\cO_{\ell_+}(-1)$ by \cite[Theorem~A]{ADM}, where $\ell_+\subset X_+$ is the exceptional curve.
    We thus get $\bS_0^2(\cA_+)=\cA_+$ and
    $\bS_0^2i_+S\cong i_+S[-2]$ since $S$ is $3$-spherical.

    Since the normal bundle of the exceptional divisor of $p_+$ is
    $\cO_{\bP^1\times\bP^1}(-1,-1)$, the defining decomposition for
    $\cT|_U$ is the pullback of that for $\cT_0$.
    It now follows by flat base change along $U\xrightarrow{h}Y_0\times\bA^1\to Y_0$
    that $\cD_1|_U=\cD_2|_U$. Varying $c$, we get
    $\cD_1|_{U_3}=\cD_2|_{U_3}$ by locality of membership.
    Moreover, since $S_c$ is the pullback of
    $S\boxtimes k_{b(c)}$, we obtain
    $\Theta(S_c)|_U\cong S_c[-2]|_U$.
    Note that this isomorphism extends to $U_3$ since both objects
    are supported over $c$.
\end{proof}

Since the two images agree on $U_3$, we can now apply descent
\cite[Theorem~3.12 and Corollary~3.17]{Des} to obtain a unique $Y$-linear
admissible component $\cD\subset\Db(W)$ so that $\cD|_{U_i}=\cD_i|_{U_i}$ for $i=1,2$.
The equivalences
$e_i|_{U_i}\colon\Db(p^{-1}(U_i))\xrightarrow{\sim}\cD|_{U_i}$ for $i=1,2$
satisfy $e_2|_{U_3}\cong(e_1|_{U_3})\circ\Theta$ on $U_3$. By linearity and \eqref{eq:OW}
they preserve pullback as well as pushforward, as the latter is given by relative Hom out of the structure sheaf. This proves
Theorem~\ref{thm:A}\eqref{item: common denominator}.

We will now prove that $\cD$ is strongly crepant as desired:
\begin{proposition}\label{prop:crepant}
Both $\Db(X)$ and $\cD$ are strongly crepant categorical resolutions of
$Y$ inside $W$. Their absolute Serre functor is $(-)\otimes \cH[4]$.
\end{proposition}
\begin{proof}
Since $p$ is a crepant resolution, the induced categorical
resolution is strongly crepant by
\cite[pp.~675--676]{Kuz} and the absolute Serre functor is as above.

By \eqref{eq:OW}, $\cD$ contains
$\bL\rho^*\Perf(Y)$. The associated pullback and pushforward for $\cD$ are
$\pi^*=\bL\rho^*$ and $\pi_*=\bR\rho_*|_{\cD}$.
Since $Y$ has rational singularities, we have $\bR\rho_*\cO_W=\cO_Y$
and thus the unit $P\to\pi_*\pi^*P$ is an isomorphism
for $P\in\Perf(Y)$ by the projection formula.

Now let $\iota\colon\cD\hookrightarrow\Db(W)$ denote the inclusion.
Tensoring the exact sequence of the exceptional divisor $j\colon E\hookrightarrow W$
with $\cO_W(E)$, we get
\[
 0\longrightarrow\cO_W\longrightarrow\cO_W(E)
 \longrightarrow j_*\cO_E(E)\longrightarrow 0.
\]
Since $\rho^!\cO_Y\cong\cO_W(E)$, we can tensor the inclusion
$\cO_W\to\cO_W(E)$ with $\iota(-)$ and apply $\iota^!$
to obtain a natural transformation
\[
 \eta\colon\id_{\cD}\longrightarrow
 \iota^!\bigl(\iota(-)\otimes\cO_W(E)\bigr)
 \cong\bS_{\cD/Y}.
\]
Note that both local components of $\cD$ lie in $\cT$, so
$\cD\subset\cT={}^\perp\cK_E$. It follows that $\iota^!$ kills
$j_*\cO_E(E)\in\cK_E$ and $\eta_{\cO_W}$ is an isomorphism.

For $i=1,2$, the projection to $\cD$ commutes with restriction \cite[Lemma~3.1 and Proposition~5.1]{KuzBaseChange},
hence $\bS_{\cD/Y}|_{U_i}\cong\bS_{\cD|_{U_i}/U_i}$. Under the $U_i$-linear
equivalence $e_i|_{U_i}\colon\Db(X_{U_i})\xrightarrow{\sim}\cD|_{U_i}$,
the latter is the identity by crepancy of $X_{U_i}\to U_i$. Choosing
such an identification, we obtain from $\eta|_{U_i}$ an endomorphism
$\alpha$ of the identity functor of $\Db(X_{U_i})$. Since
$(e_i|_{U_i})(\cO_{X_{U_i}})\cong\cO_{W_{U_i}}$, the map $\alpha_{\cO_{X_{U_i}}}$
is invertible. By naturality for $\cO_{X_{U_i}}\twoheadrightarrow\kappa(x)$
we thus see that $\alpha_{\kappa(x)}$ is invertible for every closed point $x$.

Now for any $F\in\Db(X_{U_i})$ and $j\in\bZ$, precomposition by $\alpha_F$
on $\Hom(F,\kappa(x)[j])$ agrees with postcomposition by
$\alpha_{\kappa(x)}[j]$ and is therefore invertible.
It follows that $G=\operatorname{Cone}(\alpha_F)$ satisfies
$\Hom(G,\kappa(x)[j])=0$ for all $x$ and $j$.
If we had $G\ne0$, its highest nonzero cohomology sheaf $\cH^n(G)$
would have a skyscraper quotient by Nakayama's lemma, giving a nonzero map
\[
 G\longrightarrow\cH^n(G)[-n]\longrightarrow\kappa(x)[-n],
\]
which is a contradiction. Thus $\eta$ is an isomorphism on both charts
and hence globally, so that $\cD$ is strongly crepant as desired.

Finally, since $\omega_W\cong\rho^!\cO_Y\otimes\rho^*\cH$,
it follows from Serre duality on $W$ and $Y$-linearity
that the absolute Serre functor is given by
\[
 \bS_{\cD}\cong
 \iota^!\bigl(\iota(-)\otimes\omega_W\bigr)[4]
 \cong\bS_{\cD/Y}(-)\otimes \cH[4]
 \cong(-)\otimes \cH[4].
\]
\end{proof}

\subsection{Proof of Theorem \ref{thm:A}\eqref{item: the final whopper}}\label{sec:main}
We will first show that the two categories are not equivalent.
\begin{proposition}\label{prop:inequivalent}
We have $\Db(X)\not\simeq\cD$ as $\bC$-linear triangulated categories.
\end{proposition}
\begin{proof}
Suppose we have an equivalence $\Psi\colon\Db(X)\xrightarrow{\sim}\cD$. Put
\[
 T=\bigoplus_{a=0}^1\bigoplus_{b=0}^5\cO_X(a,b)\text{ and } F=\Psi(T).
\]
Since the ambient line bundles generate $\Db(\bP^1\times\bP^5)$ by the
projective bundle formula, it follows by adjunction for the closed embedding of
$X$ that every nonzero object of $\Db(X)$ receives a nonzero map from
some shift of $T$. Thus, the same must hold for $F\in\cD$.

In particular, this means that for any $i,j\in\{1,2\}$ and any closed
point $c\in(C_i\cap U_j)\setminus Z$ there is some $k\in\bZ$ so that
\[
 0\ne\Hom_{\cD}(F,e_j(S_c)[k])
 \cong\Hom_{\Db(X_{U_j})}(G_j,S_c[k]),
\]
where $G_j=(e_j|_{U_j})^{-1}(F|_{U_j})$ and $S_c=\cO_{\ell_c}(-1)$.
Indeed, $e_j(S_c)$ is supported over $c$ by $Y$-linearity, so it belongs
to $\cD$ by locality of membership and morphisms into it can be
computed over $U_j$.

Now by derived base change \cite[0B91]{Stacks}, the groups on the right are
the fiber cohomology groups of the perfect complex obtained by restricting
$G_j^\vee$ to $\bP^1\times(C_i\cap U_j)$, tensoring by
$\cO_{\bP^1}(-1)$ and pushing down to $C_i\cap U_j$. Their dimensions
are therefore constant on a common dense open subset of $C_i$ and agree
there with the dimensions of the cohomology groups of the generic fiber,
even after extending the function field of $C_i$. We can thus put
\[
 b_{i,j}=\max\{k\mid\Hom(G_j,S_c[k])\ne0\}\in\mathbb{Z},
\]
where $c\in C_i\cap U_j$ is a general closed point.

We will first show that $b_{1,j}=b_{2,j}$. Indeed, fixing
$c\in Z\cap U_j=Z_{3-j}\ne\varnothing$, it follows from
Lemma~\ref{lem:Y}\eqref{Y2} that
\[
 R=\widehat{\cO}_{Y,c}\cong\bC[[s,t,u,a,b]]/(st-u(u+ab)),
\]
where $a=v_1$ and $b=v_2$ up to a choice of local trivialization of
$\cO_{\bP^5}(1)$ near $c$. Now on $X_R=X\times_Y\Spec R$ the incidence
equations involve $a,b$ only through $ab$. We may thus interchange $a$ and $b$
and fix $s,t,u$ and $[\lambda:\mu]$ to obtain an involution
$\sigma$ of $X_R$, which is the identity on the Cartier divisor
$\iota_D\colon D=V(z)\hookrightarrow X_R$, where $z=a-b$.
Indeed, $z$ pulls back to a nonzerodivisor on $X$ near the fiber since
$p$ is dominant and $X$ is integral, and remains so by flatness of
completion.

We now claim that $\Ext^k_{X_R}(G,G)=0$ for $k>0$, where $G=G_j|_{X_R}$.
Indeed, by flat base change and affineness of $\Spec R$, it suffices
to prove that $\cH^k(\sHom_{U_j}(G_j,G_j))=0$ for $k>0$. Since the
first bidegrees in the definition of $T$ differ by at most one, we get
$R^{>0}p_*\sEnd_{\cO_X}(T)=0$ by Lemma~\ref{lem:Y}\eqref{Y4}.
Moreover, both Serre functors are $(-)\otimes\cH[4]$ by
Proposition~\ref{prop:crepant}, so $\Psi$ commutes with twisting by
$\cH$ and thus we get
\[
 \Hom(F,F\otimes\cH^{\otimes n}[k])
 \cong\Hom(T,T\otimes\cH^{\otimes n}[k])
 \cong H^k(Y,p_*\sEnd_{\cO_X}(T)\otimes\cH^{\otimes n})=0,
\]
where $k>0$ and $n\gg0$. Here we used the projection formula and
Serre vanishing. Using Serre vanishing again, we see that the hypercohomology spectral
sequence also identifies the left side with
$H^0(Y,\cH^k(\sHom_Y(F,F))\otimes\cH^{\otimes n})$, which by global
generation after a sufficiently high twist implies
$\cH^k(\sHom_Y(F,F))=0$. Since $e_j|_{U_j}$ preserves relative Hom,
this gives what we want.

Now put $P=\sigma^*G$ and $G_D=\bL\iota_D^*G$. Then
$\bL\iota_D^*P\cong G_D$ canonically. Tensoring the resolution
$[\cO_{X_R}\xrightarrow{z}\cO_{X_R}]$ of $(\iota_D)_*\cO_D$ by $G$,
we get the triangle
\[
 G\xrightarrow{z}G\longrightarrow(\iota_D)_*G_D\longrightarrow G[1].
\]
Applying $\Hom(G,-)$ and using adjunction, we get
\[
 0=\Ext^1(G,G)\longrightarrow\Ext^1_D(G_D,G_D)
 \longrightarrow\Ext^2(G,G)=0.
\]
If instead we apply $\Hom(P,-)$ to the same triangle, we get the exact sequence
\[
 \Hom(P,G)\longrightarrow\End_D(G_D)\longrightarrow
 \Ext^1(P,G)\xrightarrow{z}\Ext^1(P,G)\longrightarrow\Ext^1_D(G_D,G_D)=0.
\]
Note that all these groups are finite $R$-modules by properness of $X_R$ over
$\Spec R$. Since $z$ lies in the maximal ideal, Nakayama's lemma gives
$\Ext^1(P,G)=0$. We can thus lift $\id_{G_D}$ to a map $P\to G$.
Its cone $K$ restricts to zero on $D$, hence the same triangle for $K$
shows that $z\colon K\to K$ is invertible. Thus
$\End(K)=z\End(K)$. As this module is again finite by properness,
Nakayama's lemma now gives $\End(K)=0$, implying $K=0$ and $\sigma^*G\cong G$.

Now the two completed branches have generic fields $\bC((b))$ and
$\bC((a))$, extending the function fields of $C_1$ and $C_2$,
respectively. The involution exchanges them and preserves
$\cO_{\bP^1}(-1)$. Thus $\sigma^*G\cong G$ identifies the cohomology
groups of the two generic fibers considered above after these field
extensions and the identification $a\leftrightarrow b$, which gives
$b_{1,j}=b_{2,j}$ as desired.

As a result, we will now write $b_j=b_{1,j}=b_{2,j}$. Furthermore,
since the two embeddings $e_1$ and $e_2$ agree over $U_3\setminus C_1$,
which contains $C_2\setminus Z$, we have $b_1=b_2$.
However, on the overlap we have
$G_1|_{U_3}\cong\Theta(G_2|_{U_3})$ and for a general closed point
$c\in C_1\setminus Z$ we have $\Theta(S_c)\cong S_c[-2]$ by
Lemma~\ref{lem:twist}. Thus
\[
 \Hom(G_2|_{U_3},S_c[k])\cong\Hom(G_1|_{U_3},S_c[k-2]).
\]
Since morphisms into $S_c$ can be computed over $U_3$, we thus get
$b_2=b_1+2=b_2+2$, which is a contradiction.
\end{proof}
Together with Proposition \ref{prop:indec} below, this proves Theorem \ref{thm:A}\eqref{item: the final whopper}.
Indeed, a common categorical subresolution would be nonzero and hence,
by Proposition \ref{prop:indec}, equivalent to both categories, contrary
to Proposition \ref{prop:inequivalent}.

\begin{proposition}\label{prop:indec}
Every $\bC$-linear semiorthogonal decomposition of $\Db(X)$ or $\cD$
has at most one nonzero component.
\end{proposition}

\begin{proof}
Let $\cB=\langle\cB_1,\cB_2\rangle$ be a decomposition of either
category $\cB=\Db(X)$ or $\cB=\cD$, where we identify $\Db(X)$
with its image under $e_1$.
For any nonempty affine open subset $U$ of $U_1$ or $U_2$
we have $\cB|_U\simeq \Db(p^{-1}(U))$, which admits no nontrivial
semiorthogonal decompositions by \cite[Theorem~3.3]{LS}.
Now note that $\cO_W\in \cB$ is nowhere zero and thus taking
the decomposition triangle $O_2\rightarrow \cO_W\rightarrow O_1\rightarrow O_2[1]$
we have $O_1|_U\neq 0$ or $O_2|_U\neq 0$.
Hence the claim follows from connectivity of $Y$
if we can show that the semi-orthogonal decomposition restricts to any such $U$.
Indeed, for any decomposition triangle
$E_2\to E\to E_1\xrightarrow{\delta}E_2[1]$, every section of $\cH$
kills $\delta$, since Serre duality gives
$\Hom(E_1,(E_2\otimes \cH)[1])\cong\Hom(E_2,E_1[3])^\vee=0$.
As $\cH$ is globally generated, the triangle thus splits locally over $Y$.
If $E|_U=0$ it hence follows that $E_1|_U=E_2|_U=0$.
Now $\cB\rightarrow\cB|_U$ is a Verdier localization
since $\Db(W)\to\Db(W_U)$ is one and the projection to $\cB$ commutes with restriction.
As the semi-orthogonal decomposition restricts to the kernel
of this localization, it also restricts to $\cB|_U$
by \cite[Proposition~4.1]{KS}, as desired.
\end{proof}

\section{Proof of Theorem \ref{thm:B}}\label{sec:point}
Recall from \cite[\S5]{BO} that our $(\cC,\cK)$ is
a categorical desingularization of $\Db(\Spec(\bC))$
if and only if $\cC$ has finite homological dimension
and $D^b(\cC)/\cK\simeq\Db(\Spec(\bC))$.

For the homological dimension claim, we first note that the canonical functor
$D^b(\cC)\rightarrow \Db([\bA^2/\text{SL}_2])$ is an equivalence
onto the full subcategory
$D^b_{0}([\bA^2/\text{SL}_2])\subset \Db([\bA^2/\text{SL}_2])$
of complexes set-theoretically supported at $0$ by \cite[0FCL]{Stacks}
applied to the opposite abelian category.
Indeed, the criterion given there holds since
for any monomorphism $F\hookrightarrow G$
with $F\in \text{Coh}_0([\bA^2/\text{SL}_2])$
and $G\in \text{Coh}([\bA^2/\text{SL}_2])$
we have $F\hookrightarrow G/\mathfrak{m}^N G$ for some $N\gg 0$
by the Artin--Rees Lemma, where $\mathfrak{m}$ is the ideal cutting out
$0\in [\bA^2/\text{SL}_2]$.
Using \cite[Lemma~2.2.8]{BFK19}, Serre duality for complexes
with proper support on $\bA^2$ and the fact that the isomorphism
$\omega_{\bA_{x,y}^2}\cong \cO_{\bA_{x,y}^2}$
given by $dx\wedge dy$ is preserved by the action of $\text{SL}_2$,
it thus follows that 
\[
\Hom_{D^b(\cC)}(E,F)^\vee= \Hom_{\Db([\bA^2/\text{SL}_2])}(E,F)^\vee\cong\Hom_{\Db([\bA^2/\text{SL}_2])}(F,E[2])=\Hom_{D^b(\cC)}(F,E[2])
\]
for any $E,F\in D^b(\cC)$ and hence $\cC$ has homological dimension $\leq 2$.

For the second part of the claim, let us put $G=\text{SL}_2$ and $R=\bC[x,y]$.
We may then regard $\cC$ as the category of $G$-equivariant finitely generated
$R$-modules supported at the origin. Since $G$ is linearly reductive,
taking invariants $Q\colon M\mapsto M^G$ is exact and computes
$\bR q_*$ termwise. It follows that $Q$ induces a functor
\[
 \overline Q\colon D^b(\cC)/\cK\longrightarrow\Db(\Spec(\bC)).
\]
By giving a finite-dimensional vector space the trivial $G$-action and
letting $R$ act by evaluation at the origin, we get an exact functor
$s$ which induces a right inverse to $\overline Q$.

It thus remains to show that $sQ$ is the identity modulo $\cK$. For any
$M\in\cC$, we put
\[
 P(M)\coloneqq\operatorname{im}\bigl(
 R\otimes_{\bC}M^G\longrightarrow M\oplus s(M^G),\quad
 f\otimes v\longmapsto(fv,f(0)v)\bigr).
\]
We clearly have $P(M)\in\cC$. Moreover, since taking invariants is exact and
$R^G=\bC$ by \cite[Corollary~7.7]{BV88}, we have
$P(M)^G=\Delta(M^G)\subset M^G\oplus M^G$. Thus both projections
\[
 M\longleftarrow P(M)\longrightarrow s(M^G)
\]
become isomorphisms upon taking invariants.

Now $P$ is additive, so we can apply it termwise on
$K^b(\cC)$ without assuming it to be exact. Since $QP\cong Q$, it preserves the subcategory
$\cN$ of complexes whose invariants are acyclic. It follows that $P$ descends to
\[
 K^b(\cC)/\cN\simeq D^b(\cC)/\cK,
\]
where both projections become natural isomorphisms. Thus
$\overline Q$ is an equivalence as desired.

Finally, any full triangulated subcategory $\cB$ of both $D^b(\cC)$ and
$\Db(\Spec(\bC))$ must vanish as for any object $E\in\cB$
the numbers $d_i=\dim_{\bC}\Hom_{\cB}(E,E[i])$ must satisfy
$d_i = d_{-i} = d_{i+2}$ for all $i$,
where the first equality uses Serre duality on $\Spec(\bC)$
and the second uses the above observed duality on $D^b(\cC)$
inherited from $\Db([\bA^2/\text{SL}_2])$.
Together with $d_i=0$ for $i\gg 0$ due to finite homological dimension,
this implies $d_0=0$ and thus $E=0$ as desired.

\bibliographystyle{unsrt}
\bibliography{bibliography}

\end{document}